\documentclass[11pt]{amsart}
\usepackage{amssymb,amsmath,color}
\usepackage[margin=2.6cm]{geometry}
\usepackage[colorlinks=true,linkcolor=blue,citecolor=blue,urlcolor=blue]{hyperref}
\hypersetup{pdftitle={Nonvanishing of the Hankel determinants of Stern's diatomic sequence},pdfauthor={Guo-Niu Han}}

\newcommand{\F}{\mathbb{F}}
\newcommand{\Z}{\mathbb{Z}}
\newcommand{\Q}{\mathbb{Q}}
\newcommand{\vv}{\nu_2}
\DeclareMathOperator{\val}{val}

\newtheorem{Theorem}{Theorem}[section]
\newtheorem{Proposition}[Theorem]{Proposition}
\newtheorem{Lemma}[Theorem]{Lemma}
\newtheorem{Corollary}[Theorem]{Corollary}
\newtheorem{Conjecture}[Theorem]{Conjecture}
\theoremstyle{remark}

\numberwithin{equation}{section}

\begin{document}

\title[Hankel determinants of Stern's diatomic sequence]
{Nonvanishing of the Hankel determinants\\ of Stern's diatomic sequence}

\author{Guo-Niu Han}
\address{I.R.M.A., UMR 7501, Universit\'e de Strasbourg et CNRS,
7 rue Ren\'e-Descartes, F-67084 Strasbourg, France}
\email{guoniu.han@unistra.fr}

\date{December 19, 2026}


\begin{abstract}
Let $(s(n))_{n\ge0}=(0,1,1,2,1,3,2,3,1,4,\dots)$ be Stern's diatomic sequence. We prove that its Hankel determinants
$H_n=\det\bigl(s(i+j)\bigr)_{0\le i,j\le n-1}$ are nonzero for every $n\ge2$, and we determine their $2$-adic
valuations. Reduction modulo~$2$ is not sufficient here: the reduced determinants $H_n/2^{n-2}$ must be studied
modulo~$4$, that is, in the ring $\Z/4\Z$, which is not a field. For this purpose we introduce the \emph{lifting
method}: a lift of the periodic Hankel continued fraction modulo~$2$ expresses the determinants modulo~$4$ through the
coefficients of an algebraic power series over~$\F_2$, and a residue computation in characteristic~$2$ shows that these
coefficients are all equal to~$1$. We also apply the method to a Stern-like sequence. Finally, we conjecture that the
shifted Hankel determinants $\det\bigl(s(i+j+1)\bigr)_{0\le i,j\le n-1}$ are nonzero for every $n\ne4$.
\end{abstract}

\maketitle

\section{Introduction}\label{sec:intro}

Stern's diatomic sequence $(s(n))_{n\ge0}$ is defined by
$$
s(0)=0,\quad s(1)=1,\qquad s(2n)=s(n),\quad s(2n+1)=s(n)+s(n+1)\quad(n\ge1).
$$
Its first terms are $0,1,1,2,1,3,2,3,1,4,3,5,2,5,3,4,1,5,\dots$ (sequence A002487 in~\cite{OEIS}).
It was introduced by Stern in 1858~\cite{Stern1858}, and was later studied by
Lehmer~\cite{Lehmer1929} and by many others. The sequence has remarkable
properties. For example, $s(n+1)$ is the number of hyperbinary representations of~$n$,
that is, of the ways to write $n$ as a sum of powers of~$2$, each power being used at
most twice~\cite{Carlitz1964,Reznick1990}; and every positive rational number appears exactly once
in the sequence $s(n)/s(n+1)$, $n\ge1$~\cite{Calkin2000Wilf}. Its generating function
has the product form~\cite{Carlitz1964}
\begin{equation}\label{eq:S}
S(x)=\sum_{n\ge0}s(n)x^n=x\prod_{k\ge0}\bigl(1+x^{2^k}+x^{2^{k+1}}\bigr).
\end{equation}
We refer to the survey of Northshield~\cite{Northshield2010} for the history and for many
other properties.

If we write $S(x)=x\,G(x)$, then the series $G(x)$ satisfies the Mahler-type functional equation
$G(x)=(1+x+x^2)\,G(x^2)$; see~\cite{Mahler1929} for Mahler functions.
Since $(1-x^{2^k})(1+x^{2^k}+x^{2^{k+1}})=1-x^{3\cdot2^k}$, we also have
$G(x)=B(x)/B(x^3)$, where $B(x)=\prod_{k\ge0}(1-x^{2^k})^{-1}$ is the generating function
of binary partitions. The sequence $(s(n))$ is not automatic, since it is unbounded,
but it is $2$-regular in the sense of Allouche and Shallit~\cite{Allouche1992Sha,Allouche2003S}.
Its generating function and its values have been studied from the arithmetic point of view:
transcendence~\cite{Coons2010}, algebraic independence with the generating function of the
twisted Stern sequence~\cite{Bundschuh2013V} (see~\cite{Bacher2010twisting} for the twist),
and continued fractions~\cite{Adamczewski2010}.

\medskip
For a power series $F(x)=\sum_{n\ge0}f_nx^n$, the \emph{Hankel determinants} of $F$ are
$$
H_n(F)=\det\bigl(f_{i+j}\bigr)_{0\le i,j\le n-1}\qquad(n\ge1),\qquad H_0(F)=1.
$$
They are closely related to continued fractions: $F$ has an expansion as a Jacobi continued
fraction if and only if $H_n(F)\ne0$ for all $n\ge1$, and the Hankel determinants are then
products of the coefficients of this continued fraction~\cite{Flajolet1980,Krattenthaler1998}.
For automatic sequences, the Hankel determinants usually have no closed form. Nevertheless,
their nonvanishing has strong arithmetic consequences.
Allouche, Peyri\`ere, Wen and Wen~\cite{Allouche1998APWW} proved that the Hankel
determinants of the Thue--Morse sequence $(\pm1)$ are nonzero (see~\cite{Bugeaud2014Han}
for a combinatorial proof), and Bugeaud~\cite{Bugeaud2011} deduced that the
Thue--Morse--Mahler numbers have irrationality exponent equal to~$2$.
Similar results were obtained for the regular paperfolding numbers~\cite{Guo2014GWW}
and for the sum of the reciprocals of the Fermat numbers~\cite{Coons2013}.
In~\cite{Han2015NT,Han2016Adv} the author introduced two tools for these problems:
reduction modulo a prime~$p$, and the \emph{Hankel continued fraction}
(or H-fraction), which exists for every power series and gives all its Hankel determinants,
including the vanishing ones. If a power series over a finite field is quadratic, then its
H-fraction is ultimately periodic~\cite{Han2016Adv}. With these results, Bugeaud, Wen,
Yao and the author~\cite{Bugeaud2015BHWW} proved that large classes of automatic numbers and Mahler numbers, including the
\emph{Stern numbers}, have irrationality exponent equal to~$2$. See also~\cite{Badziahin2019Mahler} for continued fractions of Mahler functions.

For Stern's sequence, the result used in~\cite{Bugeaud2015BHWW} concerns the
\emph{shifted} series $G(x)=S(x)/x=\sum_{n\ge0}s(n+1)x^n$.
It is proved in~\cite[Proposition~1.4]{Han2016Adv} that
$$
H_n(G)/2^{n-2}\equiv(0,0,1,1)^*\pmod 2,
$$
that is, $H_n(G)/2^{n-2}$ is an odd integer if $n\equiv2,3\pmod4$, and an even integer
otherwise. Hence $H_n(G)\ne0$ for $n\equiv2,3\pmod 4$, but nothing is said for the other
values of~$n$. In fact $H_4(G)=0$. In the present paper we consider the original
sequence, which starts with $s(0)=0$. Throughout the paper we write
$$
H_n=H_n(S)=\det\bigl(s(i+j)\bigr)_{0\le i,j\le n-1}.
$$
The first values, with their $2$-adic valuations $\vv(H_n)$, are
$$
\begin{array}{c|cccccccccccc}
n&2&3&4&5&6&7&8&9&10&11&12&13\\\hline
H_n&-1&2&4&-16&-48&-32&64&256&-1792&-7680&25600&20480\\
\vv(H_n)&0&1&2&4&4&5&6&8&8&9&10&12
\end{array}
$$
and $H_1=s(0)=0$. Our main result shows that, apart from $H_1$, they never vanish, and that the
pattern of the last row continues.

\begin{Theorem}\label{th:intro}
Let $(s(n))_{n\ge0}$ be Stern's diatomic sequence. For every $n\ge2$, the Hankel determinant
$$
H_n=\det\bigl(s(i+j)\bigr)_{0\le i,j\le n-1}
$$
is nonzero. More precisely,
$$
\vv(H_n)=\begin{cases}
n-2,&\text{if }n\not\equiv1\pmod 4,\\
n-1,&\text{if }n\equiv1\pmod 4.
\end{cases}
$$
\end{Theorem}

Equivalently, for $n\ge2$, $H_n/2^{n-2}$ is an odd integer if $n\not\equiv1\pmod4$, and $H_n/2^{n-2}\equiv2\pmod4$ if
$n\equiv1\pmod4$.

By Proposition~\ref{prop:psi}(ii) below, Theorem~\ref{th:intro} is equivalent to saying
that the series $\Psi\in\Z[[x]]$ defined by $1/G(x)=1-x-x^2+2x^3\Psi(x)$ satisfies
$\vv(H_m(\Psi))=[\,m\equiv3\pmod 4\,]$ for all $m\ge0$, where $[P]$ is the Iverson
bracket~\cite[Section~2.1]{Graham1994KP}, equal to $1$ if the statement $P$ is true and $0$ otherwise. In particular $\Psi$ has an
expansion as a Jacobi continued fraction, and
$$
S(x)=\frac{x}{1-x-x^2+2x^3\Psi(x)}.
$$

\medskip
The case $n\not\equiv1\pmod4$ follows from the method of~\cite{Han2016Adv}, by reduction modulo~$2$. The case
$n\equiv1\pmod4$ requires the reduced determinants $H_n/2^{n-2}$ modulo~$4$. This is the main difficulty: $\Z/4\Z$ is a
ring, but not a field, so the continued fractions, which give the Hankel determinants over a field, are no longer
available. To overcome this, we write the series under study as $\Gamma+2\Delta$, where $\Gamma\in\Z[[x]]$ is a lift
of its periodic H-fraction modulo~$2$. A determinant expansion then expresses each remaining determinant, modulo~$4$,
as twice a coefficient in $\F_2$, built from the convergents of the H-fraction and from the series $\Delta$ modulo~$2$. The latter
is algebraic over $\F_2(x)$. The generating function of these coefficients is a diagonal of an algebraic power series
in two variables, and a residue computation in characteristic~$2$ shows that all these coefficients equal~$1$. We call this approach the \emph{lifting method}.

\medskip
The lifting method is not specific to Stern's sequence. It is not very general
either: it works only under some conditions; in particular, the H-fraction modulo~$2$ must be periodic, with gaps of
length at most~$2$, and the series must satisfy a functional equation of Mahler type (see Section~\ref{sec:conj}). A systematic search among
the products $\prod_{k\ge0}\sigma(x^{2^k})$, where $\sigma(x)=1+c_1x+c_2x^2+c_3x^3$ with $c_1,c_2,c_3\in\{-2,\dots,2\}$,
found one more series for which reduction modulo~$2$ is not sufficient and the method works. We call its sequence of
coefficients the \emph{Stern-like sequence}.

\begin{Theorem}\label{th:second}
Let $G_1(x)=\prod_{k\ge0}\bigl(1-x^{2^{k+1}}-2x^{3\cdot2^k}\bigr)$ be the generating function of the Stern-like
sequence. For every $n\ge1$, the Hankel determinant $H_n(G_1)$ is nonzero. More precisely, for $n\ge2$,
$$
\vv\bigl(H_n(G_1)\bigr)=\begin{cases}
n-2,&\text{if }n\equiv2,3\pmod 4,\\
n-1,&\text{if }n\equiv0,1\pmod 4.
\end{cases}
$$
\end{Theorem}

\medskip
The paper is organized as follows. In Section~\ref{sec:general} we collect the general results on which the lifting
method rests, and we describe the method. In Section~\ref{sec:stern} we carry out the method for Stern's sequence and prove Theorem~\ref{th:intro}, and
in Section~\ref{sec:second} for the Stern-like sequence, proving Theorem~\ref{th:second}. Section~\ref{sec:conj} discusses
the conditions of the method and contains conjectures, in particular on the shifted Hankel determinants
$\det\bigl(s(i+j+1)\bigr)_{0\le i,j\le n-1}$.

\section{The lifting method}\label{sec:general}

In this section $F(x)$ is an arbitrary power series. We collect the general results on which the lifting method
rests: Hankel continued fractions and grafting (Subsection~\ref{sec:notation}) and Hankel determinants modulo~$4$
(Subsection~\ref{sec:mod4}). Subsection~\ref{ssec:method} describes the method in five steps. The method is
carried out for Stern's sequence in Section~\ref{sec:stern} and for the Stern-like sequence in Section~\ref{sec:second}.
Its conditions are discussed in Section~\ref{sec:conj}.

\subsection{Notation and Hankel continued fractions}\label{sec:notation}

Let $\vv$ be the $2$-adic valuation.
For $F(x)=\sum_k f_kx^k\in\Z[[x]]$ we write $\bar F=\sum_k(f_k\bmod 2)\,x^k\in\F_2[[x]]$
for its reduction modulo~$2$. Likewise, a bar over an integer or an integer matrix means
reduction modulo~$2$.

For $F(x)=\sum_k f_kx^k\in\F_2[[x]]$, the \emph{even part} and the \emph{odd part} of $F$ are
$F^e(x)=\sum_k f_{2k}x^k$ and $F^o(x)=\sum_k f_{2k+1}x^k$. Since squaring is additive in
characteristic~$2$ and $f_k^2=f_k$, we have
\begin{equation}\label{eq:evenodd}
F(x)=F^e(x)^2+x\,F^o(x)^2,
\end{equation}
and $F^e, F^o$ are the unique series in $\F_2[[x]]$ with this property.

We use the H-fractions of~\cite{Han2016Adv}: every power series $F$ has a unique expansion
$$
F(x)=\frac{v_0x^{k_0}}{U_1(x)-\dfrac{v_1x^{k_0+k_1+2}}{U_2(x)-\dfrac{v_2x^{k_1+k_2+2}}{U_3(x)-\cdots}}},
\qquad v_j\ne0,\ U_j(0)=1,\ \deg U_{j+1}\le k_j+1 .
$$
Over any field, $H_m(F)\ne0$ if and only if $m\in\{s_j\}$, where $s_j=k_0+\cdots+k_{j-1}+j$
(the index $s_j$ should not be confused with the term $s(j)$ of Stern's sequence). We also use the
following lemma. In it, the series $F$ is obtained by grafting the series $F_1$ onto a one-step H-fraction; this is the
basis of the \emph{grafting technique} introduced in~\cite[Section~2]{Han2015NT} (see also~\cite[Section~4]{Han2016Adv}).

\begin{Lemma}[{\cite{Han2016Adv}}]\label{lem:step}
If $F(x)=v_0x^k/\bigl(U(x)-x^{k+2}F_1(x)\bigr)$ with $v_0\ne0$, $\deg U\le k+1$, $U(0)=1$, then
$H_n(F)=(-1)^{k(k+1)/2}v_0^nH_{n-k-1}(F_1)$ for $n\ge k+1$.
\end{Lemma}

For $F\in\Z[[x]]$ we have $H_m(F)\equiv H_m(\bar F)\pmod2$. Hence $H_m(F)$ is odd if and only if $m$ is one of
the indices $s_j$ of the H-fraction of $\bar F$ over~$\F_2$. If $\bar F$ is quadratic over $\F_2(x)$, this
H-fraction is ultimately periodic~\cite{Han2016Adv}, and it is computed by the algorithm HFrac
of~\cite[Algorithm~3.3]{Han2016Adv}.

\subsection{Hankel determinants modulo \texorpdfstring{$4$}{4}}\label{sec:mod4}

We first state a lemma on determinants modulo~$4$.

\begin{Lemma}\label{lem:det4}
Let $A$ and $B$ be integer matrices of order $m$, and write $B=(b_{ij})$.
\begin{enumerate}
\item[(i)] $\det(A+2B)\equiv\det A+2\,\mathrm{tr}\bigl(\mathrm{adj}(A)\,B\bigr)\pmod4$.
\item[(ii)] Suppose moreover that $A$ and $B$ are symmetric,
and that $\bar A$ has rank $m-1$ over $\F_2$. Let $w=(w_0,\dots,w_{m-1})$ be the nonzero
vector of $\F_2^m$ with $\bar Aw=0$. Then
$$
\det(A+2B)\equiv\det A+2\sum_{i=0}^{m-1}w_i\,\bar b_{ii}\pmod4 .
$$
\end{enumerate}
\end{Lemma}

Both parts rest on classical facts of linear algebra (see, e.g., \cite[Sections~6.1 and~6.2]{Meyer2000}).
Part~(i) is the first-order case of the formula for the differential of a determinant,
$d\det A=\mathrm{tr}\bigl(\mathrm{adj}(A)\,dA\bigr)$, known as Jacobi's formula, and part~(ii) uses the
fact that the adjugate of a matrix of rank $m-1$ has rank one. We include a short proof for completeness.

\begin{proof}
(i) Expand $\det(A+2B)$ multilinearly in the columns. The terms that take at least two
columns from $2B$ are divisible by $4$. The terms that take exactly one column, say the
$j$-th, from $2B$ give $2\sum_ib_{ij}\,\mathrm{adj}(A)_{ji}$, by the cofactor expansion along
this column. Summing over $j$ gives $2\,\mathrm{tr}(\mathrm{adj}(A)B)$.

(ii) The kernel of $\bar A$ is a line over $\F_2$, so it is $\{0,w\}$. Since
$\bar A\,\mathrm{adj}(\bar A)=\det(\bar A)I=0$, every column of $\mathrm{adj}(\bar A)$ lies in
$\{0,w\}$, so $\mathrm{adj}(\bar A)=wv^T$ for some $v\in\F_2^m$. Since $\bar A$ has rank
$m-1$, some minor of order $m-1$ is nonzero, so $v\ne0$. The matrix $\mathrm{adj}(\bar A)$
is symmetric because $\bar A$ is, so $wv^T=vw^T$. Taking the $i$-th row with $w_i=1$
gives $v=v_iw$, hence $v=w$ and $\mathrm{adj}(\bar A)=ww^T$. By~(i), $\det(A+2B)\equiv\det A+2\,\mathrm{tr}\bigl(ww^T\bar B\bigr)\pmod4$, and
$$
\mathrm{tr}\bigl(ww^T\bar B\bigr)=w^T\bar Bw
=\sum_{i,j}w_iw_j\,\bar b_{ij}=\sum_iw_i\,\bar b_{ii}\qquad\text{in }\F_2,
$$
because $\bar B$ is symmetric, so the terms with $i\ne j$ cancel in pairs, and $w_i^2=w_i$.
\end{proof}

Next we recall the convergents of an H-fraction. Let $K$ be a field and let
$F\in K[[x]]$ have the H-fraction of Subsection~\ref{sec:notation}, with data $(v_j,k_j,U_{j+1})$ and
indices $s_j$. Define $P_0(x)=0$, $Q_0(x)=1$, $P_1(x)=v_0x^{k_0}$, $Q_1(x)=U_1(x)$ and, for $j\ge2$,
$$
P_j(x)=U_j(x)P_{j-1}(x)-v_{j-1}x^{e_{j-1}}P_{j-2}(x),\qquad
Q_j(x)=U_j(x)Q_{j-1}(x)-v_{j-1}x^{e_{j-1}}Q_{j-2}(x),
$$
where $e_j=k_{j-1}+k_j+2$. The following lemma is classical: it says that $P_j(x)/Q_j(x)$ is a Pad\'e approximant
of $F(x)$ (see, e.g., \cite[Theorems~5.2 and~5.20]{Jones1980T}). We include a short proof, which is valid over any field.

\begin{Lemma}\label{lem:conv}
For every $j\ge0$: $\deg Q_j\le s_j$, $\deg P_j\le s_j-1$, $Q_j(0)=1$, and
$Q_j(x)F(x)-P_j(x)\in x^{2s_j+k_j}\,K[[x]]$.
\end{Lemma}

\begin{proof}
Since $\deg U_j\le k_{j-1}+1$ and $s_j=s_{j-1}+k_{j-1}+1$, the degree bounds follow by induction
from the recurrences, and $Q_j(0)=1$ because $U_j(0)=1$. Let $V_{j+1}(x)\in xK[[x]]$ be the tail of the
continued fraction, so that $F(x)$ is obtained by replacing $U_{j+1}(x)$ with $U_{j+1}(x)-V_{j+1}(x)$ in the
$(j+1)$-th convergent. Then
$$
F(x)=\frac{P_{j+1}(x)-V_{j+1}(x)P_j(x)}{Q_{j+1}(x)-V_{j+1}(x)Q_j(x)},\qquad
Q_j(x)F(x)-P_j(x)=\frac{Q_j(x)P_{j+1}(x)-P_j(x)Q_{j+1}(x)}{Q_{j+1}(x)-V_{j+1}(x)Q_j(x)}.
$$
The denominator has constant term $1$. By the recurrences, $Q_jP_{j+1}-P_jQ_{j+1}=-v_jx^{e_j}(Q_{j-1}P_j-P_{j-1}Q_j)$,
and $Q_0P_1-P_0Q_1=v_0x^{k_0}$. Hence $Q_jP_{j+1}-P_jQ_{j+1}=\pm v_0\cdots v_j\,x^{k_0+e_1+\cdots+e_j}$, and
$k_0+e_1+\cdots+e_j=2(k_0+\cdots+k_{j-1})+2j+k_j=2s_j+k_j$.
\end{proof}

Over $\F_2$ every $v_j$ equals $1$. For $F\in\Z[[x]]$ we lift the H-fraction of $\bar F$ to $\Z$
as follows. Let $(1,k_j,\bar U_{j+1})$ be the data of the H-fraction of $\bar F$ over~$\F_2$, and choose odd
integers $v_j$ and polynomials $U_j(x)\in\Z[x]$ with $U_j(0)=1$, $\deg U_j\le k_{j-1}+1$, whose reductions modulo~$2$
are the $\bar U_j$. The continued fraction
\begin{equation}\label{eq:lift}
\Gamma(x)=\frac{v_0x^{k_0}}{U_1(x)-\dfrac{v_1x^{k_0+k_1+2}}{U_2(x)-\dfrac{v_2x^{k_1+k_2+2}}{U_3(x)-\cdots}}}
\in\Z[[x]]
\end{equation}
is called a \emph{lift} of the H-fraction of~$\bar F$ (see~\eqref{eq:gammadef} and~\eqref{eq:x2gammadef} for
examples).

\begin{Theorem}\label{thm:mod4}
Let $F\in\Z[[x]]$, let $s_j$, $k_j$ and $Q_j(x)\in\F_2[x]$ be the indices, the exponents and the convergent
denominators of the H-fraction of $\bar F$ over $\F_2$, and let $\Gamma$ be a lift of this H-fraction.
Then $\Gamma\equiv F\pmod2$, so that $F=\Gamma+2\Delta$ with $\Delta\in\Z[[x]]$. Let $j$ be an index with
$k_j\ge1$, and let $m=s_j+t$ with $1\le t\le k_j$.
\begin{enumerate}
\item[(i)] If $t=1$ or $t=k_j$, then
$H_m(F)\equiv2\,[x^{s_j}]\bigl(Q_j(x)\,\bar\Delta^e(x)\bigr)\pmod4$.
\item[(ii)] If $2\le t\le k_j-1$, then $H_m(F)\equiv0\pmod4$.
\end{enumerate}
\end{Theorem}

The two indices of~(i) are $m=s_j+1$ and $m=s_{j+1}-1$; they coincide when $k_j=1$.
Only the even part of $\bar\Delta$ matters. The theorem does not require $\bar F$ to be quadratic.

\begin{proof}
Reducing~\eqref{eq:lift} modulo~$2$ gives the H-fraction of $\bar F$, so $\bar\Gamma=\bar F$. Over $\Q$,
\eqref{eq:lift} satisfies the conditions of an H-fraction, since $v_j\ne0$, $U_j(0)=1$ and $\deg U_j\le k_{j-1}+1$.
By uniqueness it is the H-fraction of $\Gamma$, so $H_m(\Gamma)=0$, since $s_j<m<s_{j+1}$.

Let $A$ and $B$ be the integer Hankel matrices of order $m$ of $\Gamma$ and $\Delta$, so that
$H_m(F)=\det(A+2B)$, the matrices $A$ and $B$ are symmetric, $\det A=0$, and
$\bar A=(\bar f_{r+l})_{0\le r,l<m}$ is the Hankel matrix of $\bar F$. Write $s=s_j$ and
$Q_j(x)=\sum_{l=0}^{s}q_lx^l$, with $q_l=0$ for $l<0$ or $l>s$. For $0\le a\le t-1$ let
$w^{(a)}\in\F_2^m$ be the vector with $w^{(a)}_l=q_{s+a-l}$. Its support lies in $[a,s+a]\subseteq[0,m-1]$, so
$$
(\bar Aw^{(a)})_r=\sum_l\bar f_{r+l}\,q_{s+a-l}=[x^{s+a+r}]\bigl(Q_j(x)\bar F(x)\bigr)\qquad(0\le r<m).
$$
By Lemma~\ref{lem:conv}, $Q_j\bar F-P_j\in x^{2s+k_j}\F_2[[x]]$ with $\deg P_j<s$. Hence
$(\bar Aw^{(a)})_r=0$ whenever $a+r\le s+k_j-1$, which holds for all $r<m$ if $a\le k_j-t$.
The vectors $w^{(a)}$ are linearly independent, because $w^{(a)}_{s+a}=q_0=1$ and $w^{(a)}_l=0$ for $l>s+a$.

(ii) Here $w^{(0)}$ and $w^{(1)}$ lie in the kernel of $\bar A$. So $\bar A$ has rank at most $m-2$, all its
minors of order $m-1$ vanish, and $\mathrm{adj}(A)\equiv0\pmod2$. By Lemma~\ref{lem:det4}(i),
$H_m(F)\equiv\det A=0\pmod4$.

(i) Here $w=w^{(0)}$ lies in the kernel of $\bar A$, and $\bar A$ has rank at least $m-1$. Indeed, if $t=1$, then its
leading minor of order $m-1=s_j$ is $H_{s_j}(\bar F)\ne0$. If $t=k_j$, then $\bar A$ is obtained from the
Hankel matrix of order $s_{j+1}=m+1$ of $\bar F$, which is invertible, by deleting the last row and the last
column. So $\bar A$ has rank $m-1$, and $w$ is its nonzero kernel vector. The diagonal entries of $\bar B$ are
$\bar b_{ll}=[x^{2l}]\bar\Delta=[x^l]\bar\Delta^e$. Since $\det A=0$, Lemma~\ref{lem:det4}(ii) gives
\[
H_m(F)\equiv2\sum_{l=0}^{s}q_{s-l}\,[x^l]\bar\Delta^e(x)=2\,[x^{s}]\bigl(Q_j(x)\,\bar\Delta^e(x)\bigr)\pmod4. \qedhere
\]
\end{proof}

\subsection{The lifting method}\label{ssec:method}

Let $F\in\Z[[x]]$ be a series whose Hankel determinants are divisible by a power of~$2$ that grows with~$n$, so that
the reduction of $F$ modulo~$2$ gives no information. The lifting method has five steps.
\begin{enumerate}
\item[1.] \emph{Grafting.} One or two applications of Lemma~\ref{lem:step} remove the powers of~$2$:
$H_n(F)=\pm2^{n-c}H_{n-c}(\Psi)$, where $\Psi\in\Z[[x]]$ satisfies an exact functional equation of Mahler type.
\item[2.] \emph{Reduction modulo~$2$.} Since $\bar\Psi(x^2)=\bar\Psi(x)^2$, this equation becomes an algebraic equation
for $\bar\Psi$; when it is quadratic, the H-fraction of $\bar\Psi$ is periodic. By Subsection~\ref{sec:notation},
$H_m(\Psi)$ is odd if and only if $m\in\{s_j\}$. The other indices, $s_j<m<s_{j+1}$ for the $j$ with $k_j\ge1$, are
called the \emph{gaps}.
\item[3.] \emph{Reduction modulo~$4$.} With a lift $\Gamma$ of this H-fraction and $\Psi=\Gamma+2\Delta$,
Theorem~\ref{thm:mod4} expresses the determinants at the gaps modulo~$4$ through coefficients
$D_m=[x^{s_j}]\bigl(Q_j\bar\Delta^e\bigr)\in\F_2$.
\item[4.] \emph{The series $\bar\Delta^e$.} Inserting $\Psi=\Gamma+2\Delta$ into the functional equation, dividing by~$2$
and reducing modulo~$2$ gives an algebraic equation for~$\bar\Delta^e$.
\item[5.] \emph{Residues.} The generating function of the $D_m$ is a diagonal, computed by residues. The method succeeds
when all $D_m$ are equal to~$1$.
\end{enumerate}

\section{Stern's sequence}\label{sec:stern}

The purpose of this section is to prove Theorem~\ref{th:intro}. From now on, $S$ is the generating function~\eqref{eq:S} of
Stern's sequence, $\rho(x)=1+x+x^2$, and $G(x)=S(x)/x$, so that $G(x)=\rho(x)\,G(x^2)$. Recall that $H_n=H_n(S)=\det(s(i+j))_{0\le i,j\le n-1}$. We follow the steps of
Subsection~\ref{ssec:method}: Subsections~\ref{sec:first}--\ref{sec:end} carry out Steps~1--5 in this order.

\subsection{The first step}\label{sec:first}

We will use the grafting technique. Define $\Psi$ by
\begin{equation}\label{eq:psi}
S(x)=\frac{x}{1-x-x^2+2x^3\Psi(x)} .
\end{equation}
The first terms are
$$
\Psi(x)=1-x+2x^3-2x^4-x^5+3x^6-2x^7-x^8+5x^9-4x^{10}-3x^{11}+7x^{12}+\cdots.
$$
Write $\Psi(x)=\sum_{k\ge0}\psi_kx^k$, so that $H_m(\Psi)=\det(\psi_{i+j})_{0\le i,j<m}$.

\begin{Proposition}\label{prop:psi}
\begin{enumerate}
\item[(i)] $\Psi\in\Z[[x]]$ and $\Psi(0)=1$.
\item[(ii)] For $n\ge2$, $H_n=(-1)^{n-1}2^{n-2}\,H_{n-2}(\Psi)$.
\item[(iii)] $\Psi$ satisfies the exact Mahler equation
\begin{equation}\label{eq:mahler}
\rho(x)\,\Psi(x)=1+x^3\,\Psi(x^2).
\end{equation}
\end{enumerate}
\end{Proposition}

\begin{proof}
(i) By~\eqref{eq:psi}, $1/G(x)=1-x-x^2+2x^3\Psi(x)$. Since $G(x)\equiv \rho(x)G(x)^2\pmod2$ and $G(0)=1$, we have
$G(x)\equiv1/\rho(x)\pmod2$, so that $1/G(x)\equiv1-x-x^2\pmod2$. Moreover $1/G(x)=1-x-x^2+2x^3+\cdots$. So all
coefficients of $1/G(x)-1+x+x^2$ are even and those of $x^0,x^1,x^2$ vanish; hence $\Psi\in\Z[[x]]$ and $\Psi(0)=1$.

(ii) We have $S(x)=x/\bigl(1-x-x^2-x^3(-2\Psi(x))\bigr)$. Grafting (Lemma~\ref{lem:step}) with $F=S$, $k=1$, $v_0=1$,
$F_1=-2\Psi$ gives $H_n=-H_{n-2}(-2\Psi)=-(-2)^{n-2}H_{n-2}(\Psi)$.

(iii) Substituting $1/G(x)=1-x-x^2+2x^3\Psi(x)$ in $1/G(x^2)=\rho(x)/G(x)$ yields~\eqref{eq:mahler}.
\end{proof}

\subsection{Reduction modulo \texorpdfstring{$2$}{2}}\label{sec:mod2}

Let $\bar\Psi\in\F_2[[x]]$ be the reduction modulo~$2$ of $\Psi$
(see Subsection~\ref{sec:notation}). Its first terms are
$$
\bar\Psi(x)=1+x+x^5+x^6+x^8+x^9+x^{11}+x^{12}+x^{13}+x^{19}+\cdots.
$$
Since $\bar\Psi(x^2)=\bar\Psi(x)^2$, the Mahler equation~\eqref{eq:mahler} reduces modulo~$2$ to the quadratic equation
\begin{equation}\label{eq:quad}
x^3\bar\Psi(x)^2+\rho(x)\bar\Psi(x)+1=0\qquad\text{in }\F_2[[x]].
\end{equation}

\begin{Proposition}\label{prop:periodic}
In $\F_2[[x]]$,
$$
\bar\Psi(x)=\cfrac{1}{1+x+\cfrac{x^2}{1+x+\cfrac{x^3}{\rho(x)+x^3\bar\Psi(x)}}}.
$$
This is the H-fraction of $\bar\Psi$. It is purely periodic, with
$(v_j,k_j,U_{j+1})=\bigl((1,0,1+x),(1,0,1+x),(1,1,\rho(x))\bigr)^*$.
\end{Proposition}

The H-fraction of $\bar\Psi$ is computed from~\eqref{eq:quad} by the algorithm HFrac
of~\cite[Algorithm~3.3]{Han2016Adv}. Equation~\eqref{eq:quad} has the form
$A(x)+B(x)F(x)+C(x)F(x)^2=0$ with $A(x)=1$, $B(x)=\rho(x)$ and $C(x)=x^3$, so $B(0)=1$ and $C(0)=0$
as the algorithm requires, and the algorithm returns the periodic data above.

\begin{Corollary}\label{cor:parity}
$H_m(\Psi)$ is odd if and only if $m\not\equiv3\pmod4$.
\end{Corollary}

\begin{proof}
For the period $k=(0,0,1)^*$ one has $\{s_j\}=\{m\ge0: m\not\equiv3\pmod4\}$, and
$H_m(\Psi)\equiv H_m(\bar\Psi)\pmod 2$.
\end{proof}

\begin{Theorem}\label{th:A}
Theorem~\ref{th:intro} holds for every $n\ge2$ with $n\not\equiv1\pmod4$.
\end{Theorem}

\begin{proof}
Combine Proposition~\ref{prop:psi}(ii) and Corollary~\ref{cor:parity} with $m=n-2$.
\end{proof}

\subsection{Reduction modulo \texorpdfstring{$4$}{4}}\label{sec:w}

We apply Theorem~\ref{thm:mod4} to $F=\Psi$. By Proposition~\ref{prop:periodic}, the H-fraction of $\bar\Psi$
is periodic with $k=(0,0,1)^*$, so $s_{3i}=4i$, $s_{3i+1}=4i+1$, $s_{3i+2}=4i+2$, and $k_j\ge1$ only for
$j=3i+2$, where $k_j=1$. Let $\Gamma\in\Z[[x]]$ be the lift~\eqref{eq:lift}
of the H-fraction of $\bar\Psi$ with $v_0=1$, $v_j=-1$ for $j\ge1$, and $(U_j)_{j\ge1}=(1+x,1+x,\rho(x))^*$ read
in~$\Z[x]$. Since this H-fraction is purely periodic of period~$3$, $\Gamma$ satisfies
\begin{equation}\label{eq:gammadef}
\Gamma(x)=\cfrac{1}{1+x+\cfrac{x^2}{1+x+\cfrac{x^3}{\rho(x)+x^3\Gamma(x)}}}.
\end{equation}
Let $p(x)=1+2x+2x^2$. Clearing denominators gives the exact quadratic equation
\begin{equation}\label{eq:gammaquad}
x^3p(x)\,\Gamma(x)^2+\rho(x)p(x)\,\Gamma(x)=p(x)+2x^3.
\end{equation}
The first terms are
$$
\Gamma(x)=1-x+2x^3-4x^4+5x^5-5x^6+4x^7-x^8-3x^9+2x^{10}+7x^{11}-9x^{12}+\cdots.
$$
By Theorem~\ref{thm:mod4}, $\Gamma\equiv\Psi\pmod2$, and we write
\begin{equation}\label{eq:psidelta}
\Psi(x)=\Gamma(x)+2\Delta(x),\qquad \Delta\in\Z[[x]],
\end{equation}
where
$$
\Delta(x)=x^4-3x^5+4x^6-3x^7+4x^9-3x^{10}-5x^{11}+8x^{12}+\cdots.
$$

Over $\F_2$, signs do not matter, and the convergent denominators of the H-fraction of $\bar\Psi$ satisfy
$$
Q_j(x)=\begin{cases}
1,&j=0,\\
U_1(x),&j=1,\\
U_j(x)Q_{j-1}(x)+x^{e_{j-1}}Q_{j-2}(x),&j\ge2,
\end{cases}
$$
with $(U_j)_{j\ge1}=(1+x,\,1+x,\,\rho(x))^*$ and $(e_j)_{j\ge1}=(2,3,3)^*$.

\begin{Proposition}\label{prop:C}
Let $C_i(x)=Q_{3i+2}(x)$. Then $C_0(x)=1$, $C_1(x)=\rho(x)$, and $C_{i+2}(x)=\rho(x)\,C_{i+1}(x)+x^8C_i(x)$ for $i\ge0$.
Equivalently,
\begin{equation}\label{eq:Cgf}
\sum_{i\ge0}C_i(x)\,t^i=\frac{1}{1-\rho(x)\,t-x^8t^2}\qquad\text{in }\F_2[x][[t]].
\end{equation}
\end{Proposition}

\begin{proof}
Directly, $Q_1(x)=1+x$, $Q_2(x)=(1+x)^2+x^2=1$, $Q_3(x)=\rho(x)+x^3(1+x)$, $Q_4(x)=(1+x)Q_3(x)+x^3$, and
$Q_5(x)=(1+x)Q_4(x)+x^2Q_3(x)=\rho(x)$. In matrix form,
$$
\begin{pmatrix}Q_j(x)\\Q_{j-1}(x)\end{pmatrix}=M_j\begin{pmatrix}Q_{j-1}(x)\\Q_{j-2}(x)\end{pmatrix},
\qquad M_j=\begin{pmatrix}U_j(x)&x^{e_{j-1}}\\1&0\end{pmatrix}.
$$
Hence
$\bigl(C_{i+1}(x),Q_{3i+4}(x)\bigr)^T=M\bigl(C_i(x),Q_{3i+1}(x)\bigr)^T$ with
$$
M=\begin{pmatrix}1+x&x^2\\1&0\end{pmatrix}\begin{pmatrix}1+x&x^3\\1&0\end{pmatrix}
\begin{pmatrix}\rho(x)&x^3\\1&0\end{pmatrix},
$$
independent of $i$. A direct computation over $\F_2$ gives
$\mathrm{tr}\,M=(1+x)^2\rho(x)+x^2\rho(x)=\rho(x)$ and $\det M=x^{8}$. By Cayley--Hamilton, $M^2=\rho(x)M+x^8I$,
which gives the recurrence. The generating function follows from
$C_1(x)-\rho(x)C_0(x)=0$.
\end{proof}

\begin{Corollary}\label{cor:Dm}
For every $i\ge0$, $H_{4i+3}(\Psi)\equiv2D_{4i+3}\pmod4$, where
$$
D_{4i+3}=[x^{4i+2}]\bigl(C_i(x)\,\bar\Delta^e(x)\bigr)\in\F_2 .
$$
\end{Corollary}

\begin{proof}
Apply Theorem~\ref{thm:mod4}(i) with $j=3i+2$, $s_j=4i+2$ and $k_j=t=1$, so that $m=4i+3$.
\end{proof}

\noindent
\emph{Example.} The first terms of $\bar\Delta^e$ are
$$
\bar\Delta^e(x)=x^2+x^5+x^8+x^9+x^{10}+x^{11}+x^{12}+x^{13}+x^{14}+x^{17}+x^{19}+x^{20}+\cdots,
$$
and by Proposition~\ref{prop:C}, $C_0(x)=1$, $C_1(x)=\rho(x)$, $C_2(x)=1+x^2+x^4+x^8$ and $C_3(x)=1+x+x^3+x^5+x^6$. Hence
$$
D_3=[x^2]\,\bar\Delta^e=1,\quad D_7=[x^6]\bigl(C_1\bar\Delta^e\bigr)=1,\quad D_{11}=[x^{10}]\bigl(C_2\bar\Delta^e\bigr)=1,\quad
D_{15}=[x^{14}]\bigl(C_3\bar\Delta^e\bigr)=1,
$$
and indeed $H_3(\Psi)=-2$, $H_7(\Psi)=2$, $H_{11}(\Psi)=10$ and $H_{15}(\Psi)=74$ are all congruent to $2$ modulo~$4$.

\subsection{The series \texorpdfstring{$\bar\Delta^e$}{Delta e}}\label{sec:e}

Since $\bar p(x)=1$, reducing~\eqref{eq:gammaquad} modulo~$2$ gives
\begin{equation}\label{eq:Kred3}
x^3\bar\Gamma(x)^2+\rho(x)\bar\Gamma(x)=1 .
\end{equation}
For $P\in\Z[[x]]$ put $\beta(P)=\bigl(P(x)^2-P(x^2)\bigr)/2$; it lies in $\Z[[x]]$ because $P(x)^2\equiv P(x^2)\pmod2$.
We compute $\bar\beta(\Gamma)$ with the following elementary fact, which is used again in Section~\ref{sec:second}.

\begin{Lemma}\label{lem:taylor}
Let $q(z)=c_2z^2+c_1z+c_0$ with $c_0,c_1,c_2\in\Z((x))$, and let $\gamma,z_0\in\Z((x))$ satisfy $q(\gamma)=0$ and
$z_0\equiv\gamma\pmod2$. Then $q(z_0)\equiv c_1(z_0-\gamma)\pmod4$.
\end{Lemma}

\begin{proof}
We have
$$
q(z_0)=q(z_0)-q(\gamma)=c_2(z_0-\gamma)(z_0+\gamma)+c_1(z_0-\gamma)\equiv c_1(z_0-\gamma)\pmod4,
$$
since $z_0-\gamma\equiv z_0+\gamma\equiv0\pmod2$.
\end{proof}

\begin{Proposition}\label{prop:e}
Recall that $\Delta(x)$ is defined by~\eqref{eq:psidelta}. The series $\bar\Delta^e$ is the unique solution in $\F_2[[x]]$ of the equation
\begin{equation}\label{eq:AS}
\rho(x)^3\,\bigl(x\,\bar\Delta^e(x)^2+\bar\Delta^e(x)\bigr)=x^2(1+x)(1+x^3+x^4).
\end{equation}
\end{Proposition}

\begin{proof}
We omit the variable $x$ when no confusion can arise. First, we compute $\bar\beta(\Gamma)$. Replacing $x$ by $x^2$
in~\eqref{eq:gammaquad} shows that $\gamma=\Gamma(x^2)$ is a root of
$$
q(z)=x^6p(x^2)\,z^2+\rho(x^2)p(x^2)\,z-p(x^2)-2x^6 .
$$
Put $z_0=\Gamma^2$, so that $z_0-\gamma=2\beta(\Gamma)$. Since
$\rho(x^2)p(x^2)\equiv\rho^2\pmod2$, Lemma~\ref{lem:taylor} gives $q(\Gamma^2)\equiv2\rho^2\beta(\Gamma)\pmod4$. On the other hand,
by~\eqref{eq:gammaquad}, $x^3\Gamma^2=1-\rho\Gamma+2x^3/p$, so $x^6\Gamma^4\equiv(1-\rho\Gamma)^2\pmod4$, and
$\rho(x^2)=\rho^2-2x\rho$. Hence
$$
q(\Gamma^2)\equiv p(x^2)\bigl((1-\rho\Gamma)^2+(\rho^2-2x\rho)\Gamma^2-1\bigr)-2x^6
=2p(x^2)\rho\bigl((\rho-x)\Gamma^2-\Gamma\bigr)-2x^6\pmod4 .
$$
Dividing by $2$, reducing modulo~$2$ and using $\rho\bar\Gamma=1+x^3\bar\Gamma^2$, we get
\begin{equation}\label{eq:betaG}
\rho^2\bar\beta(\Gamma)=\rho(1+x^2)\bar\Gamma^2+\rho\bar\Gamma+x^6=(1+x+x^4)\,\bar\Gamma^2+1+x^6 .
\end{equation}

Next, inserting~\eqref{eq:psidelta} into~\eqref{eq:mahler} gives, exactly,
$$
2\bigl(\rho(x)\Delta(x)-x^3\Delta(x^2)\bigr)=1+x^3\Gamma(x^2)-\rho(x)\Gamma(x)
=2\Bigl(1-\rho\Gamma+\frac{x^3}{p}-x^3\beta(\Gamma)\Bigr),
$$
since $\Gamma(x^2)=\Gamma^2-2\beta(\Gamma)$ and $1+x^3\Gamma^2-\rho\Gamma=2(1-\rho\Gamma+x^3/p)$ by~\eqref{eq:gammaquad}. Divide
by~$2$ and reduce modulo~$2$, using $\Delta(x^2)\equiv\Delta(x)^2$, \eqref{eq:Kred3} and~\eqref{eq:betaG}:
$$
\rho\bar\Delta+x^3\bar\Delta^2=x^3\bar\Gamma^2+x^3+x^3\bar\beta(\Gamma)=\frac{(x^4+x^5)\,\bar\Gamma^2}{\rho^2}+x^5
=T^2+x\,(T+x^2)^2,\qquad T=\frac{x^2\bar\Gamma}{\rho}.
$$

Finally, write $Z=\bar\Delta^e$ and $Y=\bar\Delta^o$, so that $\bar\Delta=Z^2+xY^2$ by~\eqref{eq:evenodd}. Then
$$
\rho\bar\Delta+x^3\bar\Delta^2=\bigl((1+x)Z+xY\bigr)^2+x\bigl(Z+(1+x)Y+x\bar\Delta\bigr)^2,
$$
and the uniqueness in~\eqref{eq:evenodd} gives $(1+x)Z+xY=T$ and $Z+(1+x)Y+x\bar\Delta=T+x^2$. Multiplying the first equation
by $1+x$, the second by~$x$, and adding, we get $\rho Z+x^2\bar\Delta=T+x^3$. Moreover
$x^2\bar\Delta=x^2Z^2+x(xY)^2=x^2Z^2+x\bigl(T+(1+x)Z\bigr)^2=x\rho Z^2+xT^2$. Hence, by~\eqref{eq:Kred3},
$$
\rho\,(xZ^2+Z)=T+xT^2+x^3=\frac{x^2(\rho\bar\Gamma+x^3\bar\Gamma^2)}{\rho^2}+x^3=\frac{x^2}{\rho^2}+x^3
=\frac{x^2(1+x)(1+x^3+x^4)}{\rho^2},
$$
which is~\eqref{eq:AS}. If $\hat\Delta$ is a second
solution, then $(Z+\hat\Delta)(x(Z+\hat\Delta)+1)=0$, so $\hat\Delta=Z$ or $\hat\Delta=Z+1/x\notin\F_2[[x]]$.
\end{proof}

\subsection{End of the proof}\label{sec:end}

We now compute the coefficients $D_{4i+3}=[x^{4i+2}]\bigl(C_i(x)\,\bar\Delta^e(x)\bigr)$ of Corollary~\ref{cor:Dm}
from the two relations~\eqref{eq:Cgf} and~\eqref{eq:AS}. Let $\mathcal{A}(y)=\sum_{i\ge0}D_{4i+3}\,y^i$; it remains to prove
that $\mathcal{A}(y)=1/(1-y)$ in $\F_2[[y]]$. Over $\F_2$, signs do not matter. By~\eqref{eq:Cgf}, $D_{4i+3}$ is the coefficient
of $x^{4i+2}t^i$ in the power series $\bar\Delta^e(x)/\bigl(1+\rho(x)\,t+x^8t^2\bigr)$. Replacing $t$ by $t^4$ and multiplying by~$t^2$, we see
that $z^2\mathcal{A}(z^4)=\sum_{i\ge0}D_{4i+3}\,z^{4i+2}$ is the diagonal of the algebraic power series
$t^2\bar\Delta^e(x)/\bigl(1+\rho(x)\,t^4+x^8t^8\bigr)$ in the two variables $x$ and $t$. So $\mathcal{A}$ is algebraic by the theorems of
Furstenberg~\cite{Furstenberg1967} (for rational functions) and Deligne~\cite{Deligne1984}; see also Denef and
Lipshitz~\cite{Denef1987Lipshitz} for an elementary proof. We compute it explicitly.

We work in the ring $\F_2((x))[[y]]$ of
power series in $y$ with coefficients in $\F_2((x))$, with $[x^m]$ applied coefficientwise in~$y$. Substituting
$t=y/x^4$ in~\eqref{eq:Cgf} gives
$$
\sum_{i\ge0}C_i(x)\,x^{-4i}y^i=\frac{1}{1+\rho(x)\,x^{-4}y+y^2}:
$$
the factor $x^8$ in~\eqref{eq:Cgf} exactly matches the step $x^{4i}$. Hence
\begin{equation}\label{eq:diag}
\mathcal{A}(y)=[x^2]\,\frac{\bar\Delta^e(x)}{1+\rho(x)\,x^{-4}y+y^2}=[x^{-1}]\,\frac{x\,\bar\Delta^e(x)}{V(x)},\qquad
V(x)=(1+y)^2x^4+y\,\rho(x).
\end{equation}

Over the complex numbers, the diagonal of a rational function is a contour integral, and it can be computed by residues;
see~\cite[Section~2]{Furstenberg1967}. (In positive characteristic, Furstenberg's proof uses the Frobenius map instead.) We
use a formal version of this residue computation over~$\F_2$: the coefficient~\eqref{eq:diag} becomes a sum over the roots
of $V$ (Lemma~\ref{lem:res}). This applies although $\bar\Delta^e$ is not rational, since $\bar\Delta^e$ depends on $x$
only. Two features of characteristic~$2$ make this sum explicit: $V'(x)=y$ is a constant, and for $u=x\bar\Delta^e$
equation~\eqref{eq:AS} takes the form $u^2+u=a$, which is preserved under summation over the roots
(Lemma~\ref{lem:sum}). Let ``$\val$'' be the valuation of an algebraic
closure of $\F_2((y))$ with $\val(y)=1$. The facts we use on valuations and their extensions to algebraic extensions are
standard, and can be found in~\cite[Chapter~II]{Neukirch1999} and~\cite[Chapitre~II]{Serre1968}. In particular, a finite extension
of $\F_2((y))$ is complete for~$\val$, so
$f(\xi)=\sum_n\varepsilon_n\xi^n$ converges for $f=\sum_n\varepsilon_nx^n\in\F_2[[x]]$ and $\xi$ in such an extension with
$\val(\xi)>0$.

\begin{Lemma}\label{lem:res}
Let $d\ge1$, let $\eta(y)\in\F_2[[y]]$ with $\eta(0)\ne0$, let $W(x)\in\F_2[[y]][x]$ have degree less than $d$
in~$x$, and put $V(x)=\eta(y)\,x^d+y\,W(x)$. Assume that $V$ has $d$ distinct roots $x_1,\dots,x_d$ in an algebraic closure of
$\F_2((y))$. Then $\val(x_i)\ge1/d$ for all~$i$, and for every $f\in\F_2[[x]]$, in $\F_2((x))[[y]]$,
\begin{equation}\label{eq:res}
[x^{-1}]\,\frac{f(x)}{V(x)}=\sum_{i=1}^d\frac{f(x_i)}{V'(x_i)} .
\end{equation}
\end{Lemma}

\begin{proof}
Let $\mu=\val(x_i)$, and suppose $\mu<1/d$. Since $\eta(0)\ne0$, $\val(\eta(y))=0$, so $\val\bigl(\eta(y)x_i^d\bigr)=d\mu<1$. On
the other hand, $\val\bigl(yW(x_i)\bigr)\ge1$ if $\mu\ge0$, and $\val\bigl(yW(x_i)\bigr)\ge1+(d-1)\mu>d\mu$ if $\mu<0$. In both cases
$\val\bigl(yW(x_i)\bigr)>d\mu$, which contradicts $\eta(y)x_i^d=-yW(x_i)$. Hence $\mu\ge1/d$.

In $\F_2((x))[[y]]$ we have $1/V=\sum_{k\ge0}T_k$ with
$$
T_k=\frac{(-1)^ky^kW^k}{\eta^{k+1}x^{d(k+1)}} .
$$
Each $T_k$ is a Laurent polynomial in $x$ with coefficients in $y^k\F_2[[y]]$, and its exponents of $x$ lie between
$-d(k+1)$ and $-d-k$. So the coefficient of $x^{-n-1}$ in $\sum_kT_k$ is the finite sum
$\pi_n=\sum_{k\le n+1-d}[x^{-n-1}]T_k$, and $\sum_kT_k$ also converges in $\F_2[[y]][[x^{-1}]]$. There it is again an
inverse of~$V$, since $V\sum_{k<K}T_k=1-\bigl(-yW/(\eta x^d)\bigr)^K$ and the last term tends to~$0$. Let $\mathcal K$ be the
extension of $\F_2((y))$ generated by the roots. In the field $\mathcal K((x^{-1}))$ the inverse of $V$ is unique, and since
the roots are distinct it is given by partial fractions:
$$
\frac1V=\sum_{i=1}^d\frac{1}{V'(x_i)\,(x-x_i)}=\sum_{n\ge0}\Bigl(\sum_{i=1}^d\frac{x_i^n}{V'(x_i)}\Bigr)x^{-n-1}.
$$
Hence $\pi_n=\sum_ix_i^n/V'(x_i)$ for all $n\ge0$. Now let $f=\sum_n\varepsilon_nx^n$. In $\F_2((x))[[y]]$, the
coefficient of $y^j$ in $f/V$ involves only the $T_k$ with $k\le j$, and $[x^{-1}](x^nT_k)=0$ for $n\ge d(k+1)$; so
$[x^{-1}](f/V)=\sum_n\varepsilon_n\pi_n$, where only finitely many terms contribute to each power of $y$. Finally
$\sum_n\varepsilon_n\pi_n=\sum_i\sum_n\varepsilon_nx_i^n/V'(x_i)=\sum_if(x_i)/V'(x_i)$, the sums converging since
$\val(x_i)>0$.
\end{proof}

\begin{Lemma}\label{lem:sum}
Let $\mathcal K$ be a finite extension of $\F_2((y))$.
\begin{enumerate}
\item[(a)] If $u_1,\dots,u_d\in\mathcal K$ satisfy $u_i^2+u_i=a_i$, then $\Theta=\sum_iu_i$ satisfies
$\Theta^2+\Theta=\sum_ia_i$.
\item[(b)] If $\Theta\in\F_2((y))$ satisfies $\Theta^2+\Theta=b$ and $\val(\Theta)>0$, then $\Theta$ is the unique root of
$z^2+z=b$ with positive valuation.
\end{enumerate}
\end{Lemma}

\begin{proof}
(a) In characteristic~$2$, $(\sum_iu_i)^2=\sum_iu_i^2$. (b) The other root is $\Theta+1$, and $\val(\Theta+1)=0$.
\end{proof}

\begin{Proposition}\label{prop:diag}
We have $\sum_{i\ge0}D_{4i+3}\,y^i=1/(1-y)$ in $\F_2[[y]]$.
\end{Proposition}

\begin{proof}
The polynomial $V$ of~\eqref{eq:diag} is the polynomial of Lemma~\ref{lem:res} with $d=4$, $\eta(y)=(1+y)^2$ and $W(x)=\rho(x)$. In characteristic~$2$,
$V'(x)=y$. Since $V'$ is a nonzero constant, $V$ has four distinct roots $x_1,\dots,x_4$, with $\val(x_i)\ge1/4$, and
Lemma~\ref{lem:res} gives
$$
\mathcal{A}(y)=\frac{\Theta}{y},\qquad \Theta=\sum_{i=1}^4x_i\,\bar\Delta^e(x_i).
$$

By~\eqref{eq:AS}, the series $u=x\bar\Delta^e(x)$ satisfies $u^2+u=xc(x)$, where
$c(x)=x^2(1+x)(1+x^3+x^4)/\rho(x)^3$. Hence $u_i=x_i\bar\Delta^e(x_i)$ satisfies $u_i^2+u_i=x_ic(x_i)$, and
Lemma~\ref{lem:sum}(a) gives
$$
\Theta^2+\Theta=\sum_{i=1}^4x_i\,c(x_i).
$$
Put $\lambda=(1+y)^2/y$. Since $V(x_i)=0$, we have $\rho(x_i)=\lambda x_i^4$, so
$$
x_ic(x_i)=\frac{x_i^3(1+x_i)(1+x_i^3+x_i^4)}{\lambda^3x_i^{12}}
=\lambda^{-3}\bigl(z_i^9+z_i^8+z_i^6+z_i^4\bigr),\qquad z_i=\frac1{x_i},
$$
because $(1+x)(1+x^3+x^4)=1+x+x^3+x^5$. The $z_i$ are the roots of $z^4V(1/z)/y=z^4+z^3+z^2+\lambda$. Let
$w_k=\sum_iz_i^k$. The elementary symmetric functions of the $z_i$ are $1,1,0,\lambda$, so Newton's identities (the classical identities between the
power sums and the elementary symmetric functions) give
$w_1=1$, $w_2=w_1^2=1$ and $w_3=w_2+w_1+3\cdot0=0$. Since $z_i^4=z_i^3+z_i^2+\lambda$, we have $w_k=w_{k-1}+w_{k-2}+\lambda w_{k-4}$ for $k\ge4$, with
$w_0=4=0$. This gives
$$
w_4=1,\quad w_5=1+\lambda,\quad w_6=0,\quad w_7=1+\lambda,\quad w_8=1,\quad w_9=\lambda^2 .
$$
Hence
$$
\Theta^2+\Theta=\lambda^{-3}(w_9+w_8+w_6+w_4)=\frac1\lambda=\frac{y}{(1+y)^2}.
$$
The two roots of $z^2+z=y/(1+y)^2$ are $y/(1+y)$ and $1/(1+y)$. Now $\Theta=y\mathcal{A}(y)$ lies in $\F_2[[y]]$, and
$\val(\Theta)>0$ since $\val(x_i)>0$. By Lemma~\ref{lem:sum}(b), $\Theta=y/(1+y)$, and $\mathcal{A}(y)=1/(1+y)=1/(1-y)$.
\end{proof}

\begin{proof}[Proof of Theorem~\ref{th:intro}]
By Theorem~\ref{th:A}, only the case $n\equiv1\pmod4$ remains. Write $m=n-2\equiv3\pmod4$.
By Proposition~\ref{prop:psi}(ii), $\vv(H_n)=n-2+\vv(H_m(\Psi))$, and by Corollary~\ref{cor:Dm},
$H_m(\Psi)\equiv2D_m\pmod4$. By Proposition~\ref{prop:diag}, $D_m=1$. Hence $\vv(H_m(\Psi))=1$ and $\vv(H_n)=n-1$.
\end{proof}

\section{The Stern-like sequence}\label{sec:second}

In this section we prove Theorem~\ref{th:second} by the lifting method of Subsection~\ref{ssec:method}. We reuse
the symbols $\rho$, $G$, $\Psi$, $\Gamma$, $\Delta$, $Q_j$, $M$, $D$, $\mathcal{A}$, $V$, $\lambda$, $\Theta$ and $x_i$ of
Section~\ref{sec:stern} with new meanings; this causes no confusion. Let
$$
G(x)=G_1(x)=\prod_{k\ge0}\bigl(1-x^{2^{k+1}}-2x^{3\cdot2^k}\bigr)=1-x^2-2x^3-x^4-x^6+2x^7+x^8+4x^9+\cdots,
$$
so that $G(x)=\rho(x)\,G(x^2)$ with $\rho(x)=1-x^2-2x^3$. Its first Hankel determinants are, for $n=1,\dots,10$,
$$
1,\ -1,\ -2,\ 8,\ -16,\ -432,\ 160,\ 5248,\ 47872,\ -2326784.
$$

Compared with Stern's sequence, the new feature is that the gaps of the H-fraction modulo~$2$ have length~$2$:
Theorem~\ref{thm:mod4} is used with $k_j=2$, at both indices $t=1$ and $t=k_j=2$ of each gap.

\subsection{The first step}\label{sec:x2first}

We will use the grafting technique. Define $\Psi$ by
\begin{equation}\label{eq:x2psi}
G(x)=\cfrac{1}{1+\cfrac{x^2}{1-2x-2x^2\Psi(x)}} .
\end{equation}
The first terms are $\Psi(x)=-1+2x-2x^2+5x^4-16x^5+35x^6-62x^7+\cdots$.

\begin{Proposition}\label{prop:x2graft}
\begin{enumerate}
\item[(i)] $\Psi\in\Z[[x]]$.
\item[(ii)] For $n\ge2$, $H_n(G)=(-1)^{n-1}2^{n-2}H_{n-2}(\Psi)$.
\item[(iii)] $\Psi$ satisfies the exact equation $\Phi\bigl(\Psi(x),\Psi(x^2)\bigr)=0$, where
\begin{equation}\label{eq:x2f}
\Phi(u,v)=2x^4(1+2x)\,uv+x^4(3-2x)\,v-(1+2x-x^2-4x^3)\,u-(1-x)^2(1+2x).
\end{equation}
\end{enumerate}
\end{Proposition}

\begin{proof}
(i) By~\eqref{eq:x2psi}, $1-2x-2x^2\Psi=B$ with $B=x^2G/(1-G)$. Modulo $2$ we have $G\equiv\bar\rho\,G^2$ with
$\bar\rho=(1+x)^2$, so $G\equiv1/(1+x^2)\pmod2$. Since $G=1-x^2-2x^3-\cdots$, the series $(1-G)/x^2\in\Z[[x]]$ has
constant term~$1$. Hence $B=G\big/\bigl((1-G)/x^2\bigr)\in\Z[[x]]$, $B\equiv1\pmod2$, and $B=1-2x+O(x^2)$. So all
coefficients of $1-2x-B$ are even and those of $x^0,x^1$ vanish; hence $\Psi=(1-2x-B)/(2x^2)\in\Z[[x]]$.

(ii) We have $G=1/\bigl(1-x^2F_1\bigr)$ with $F_1=-1/\bigl(1-2x-x^2\cdot2\Psi\bigr)$. Grafting twice
(Lemma~\ref{lem:step}, with $k=0$) gives $H_n(G)=H_{n-1}(F_1)=(-1)^{n-1}H_{n-2}(2\Psi)$.

(iii) Put $T(x)=1-2x-2x^2\Psi(x)$, so that $1/G=1+x^2/T$ by~\eqref{eq:x2psi}. Substitute this in
$1/G(x^2)=\rho(x)/G(x)$ and multiply by $T(x)T(x^2)$. A direct expansion gives
$$
\rho(x)\bigl(T(x)+x^2\bigr)T(x^2)-T(x)\bigl(T(x^2)+x^4\bigr)=-2x^4\Phi\bigl(\Psi(x),\Psi(x^2)\bigr),
$$
and the left-hand side vanishes.
\end{proof}

\subsection{Reduction modulo \texorpdfstring{$2$}{2}}\label{sec:x2mod2}

Modulo $2$, $\bar\Psi(x^2)=\bar\Psi(x)^2$, and~\eqref{eq:x2f} becomes
\begin{equation}\label{eq:x2quad}
x^4\bar\Psi(x)^2+(1+x^2)\bar\Psi(x)+1+x^2=0.
\end{equation}

\begin{Proposition}\label{prop:x2periodic}
In $\F_2[[x]]$,
$$
\bar\Psi(x)=\cfrac{1}{1+\cfrac{x^4}{1+x^2+x^4\bar\Psi(x)}}.
$$
This is the H-fraction of $\bar\Psi$. It is purely periodic, with
$(v_j,k_j,U_{j+1})=\bigl((1,0,1),(1,2,1+x^2)\bigr)^*$.
\end{Proposition}

The H-fraction of $\bar\Psi$ is computed from~\eqref{eq:x2quad} by the algorithm HFrac
of~\cite[Algorithm~3.3]{Han2016Adv}. Equation~\eqref{eq:x2quad} has the form $A(x)+B(x)F(x)+C(x)F(x)^2=0$ with
$A(x)=B(x)=1+x^2$ and $C(x)=x^4$, so $B(0)=1$ and $C(0)=0$ as the algorithm requires, and the algorithm returns the
periodic data above.

\begin{Corollary}\label{cor:x2parity}
$H_m(\Psi)$ is odd if and only if $m\equiv0,1\pmod4$.
\end{Corollary}

\begin{proof}
For the period $k=(0,2)^*$ one has $\{s_j\}=\{m\ge0: m\equiv0,1\pmod4\}$, and $H_m(\Psi)\equiv H_m(\bar\Psi)\pmod 2$.
\end{proof}

\begin{Theorem}\label{th:x2A}
Theorem~\ref{th:second} holds for every $n\ge2$ with $n\equiv2,3\pmod4$.
\end{Theorem}

\begin{proof}
Combine Proposition~\ref{prop:x2graft}(ii) and Corollary~\ref{cor:x2parity} with $m=n-2$.
\end{proof}

\subsection{Reduction modulo \texorpdfstring{$4$}{4}}\label{sec:x2mod4}

We apply Theorem~\ref{thm:mod4} to $F=\Psi$. By Proposition~\ref{prop:x2periodic}, the H-fraction of $\bar\Psi$ is
periodic with $k=(0,2)^*$, so $s_{2i}=4i$, $s_{2i+1}=4i+1$, and $k_j\ge1$ only for $j=2i+1$, where $k_j=2$.
Let $\Gamma\in\Z[[x]]$ be the lift~\eqref{eq:lift} of the H-fraction
of $\bar\Psi$ with $v_0=1$, $v_j=-1$ for $j\ge1$ and $(U_j)_{j\ge1}=(1,1+x^2)^*$. Since this H-fraction is purely
periodic of period~$2$, $\Gamma$ satisfies
\begin{equation}\label{eq:x2gammadef}
\Gamma(x)=\cfrac{1}{1+\cfrac{x^4}{1+x^2+x^4\Gamma(x)}}.
\end{equation}
Clearing denominators gives the exact quadratic equation
\begin{equation}\label{eq:x2gammaquad}
x^4\Gamma(x)^2+(1+x^2)\Gamma(x)-(1+x^2)=0.
\end{equation}
The first terms are
$$
\Gamma(x)=1-x^4+x^6+x^8-3x^{10}+8x^{14}+\cdots.
$$
Only even powers of $x$ occur in~\eqref{eq:x2gammadef}, so $\Gamma(x)=\Gamma_0(x^2)$ with
$\Gamma_0(x)=1/\bigl(1+x^2/(1+x+x^2\Gamma_0(x))\bigr)$. By Theorem~\ref{thm:mod4}, $\Gamma\equiv\Psi\pmod2$, and we write
\begin{equation}\label{eq:x2psidelta}
\Psi(x)=\Gamma(x)+2\Delta(x),\qquad\Delta\in\Z[[x]],
\end{equation}
where
$$
\Delta(x)=-1+x-x^2+3x^4-8x^5+17x^6-31x^7+45x^8-52x^9+30x^{10}+61x^{11}+\cdots.
$$

Over $\F_2$, signs do not matter, and the convergent denominators of the H-fraction of $\bar\Psi$ satisfy
$$
Q_j(x)=\begin{cases}
1,&j=0,1,\\
U_j(x)Q_{j-1}(x)+x^4Q_{j-2}(x),&j\ge2,
\end{cases}
$$
with $(U_j)_{j\ge1}=(1,1+x^2)^*$.

\begin{Proposition}\label{prop:x2C}
We have $Q_{2i+1}(x)=c_i(x^2)$ for all $i\ge0$, where the polynomials $c_i\in\F_2[x]$ are defined by
\begin{equation}\label{eq:x2cgf}
\sum_{i\ge0}c_i(x)\,t^i=\frac{1}{1-(1+x)\,t-x^4t^2}\qquad\text{in }\F_2[x][[t]].
\end{equation}
\end{Proposition}

\begin{proof}
As in the proof of Proposition~\ref{prop:C},
$\bigl(Q_{2i+3}(x),Q_{2i+2}(x)\bigr)^T=M\bigl(Q_{2i+1}(x),Q_{2i}(x)\bigr)^T$ with
$$
M=\begin{pmatrix}1&x^4\\1&0\end{pmatrix}\begin{pmatrix}1+x^2&x^4\\1&0\end{pmatrix}
=\begin{pmatrix}1+x^2+x^4&x^4\\1+x^2&x^4\end{pmatrix},
$$
independent of $i$. Since $\mathrm{tr}\,M=1+x^2$ and $\det M=x^8$, Cayley--Hamilton gives $M^2=(1+x^2)M+x^8I$, hence
$Q_{2i+5}(x)=(1+x^2)Q_{2i+3}(x)+x^8Q_{2i+1}(x)$. With $Q_1(x)=1$ and $Q_3(x)=1+x^2$, this is the claim.
\end{proof}

Let $E=(\bar\Delta^e)^o$ be the odd part of the even part of $\bar\Delta$.

\begin{Corollary}\label{cor:x2Di}
For every $i\ge0$,
\begin{equation}\label{eq:x2Di}
H_{4i+2}(\Psi)\equiv H_{4i+3}(\Psi)\equiv2D_i\pmod4,\qquad D_i=[x^{2i}]\bigl(c_i(x)\,E(x)\bigr)\in\F_2 .
\end{equation}
\end{Corollary}

\begin{proof}
Apply Theorem~\ref{thm:mod4}(i) with $j=2i+1$, $s_j=4i+1$, $k_j=2$, and $t=1$ or $t=2$, so that $m=4i+2$ or $m=4i+3$:
$H_m(\Psi)\equiv2\,[x^{4i+1}]\bigl(Q_{2i+1}(x)\,\bar\Delta^e(x)\bigr)\pmod4$. By Proposition~\ref{prop:x2C},
$Q_{2i+1}(x)=c_i(x^2)=c_i(x)^2$ contains only even powers of~$x$, so
$[x^{4i+1}]\bigl(Q_{2i+1}\bar\Delta^e\bigr)=[x^{4i+1}]\bigl(x\,(c_iE)^2\bigr)=[x^{2i}]\bigl(c_iE\bigr)$.
\end{proof}

\noindent
\emph{Remark.} In Corollary~\ref{cor:Dm} the whole series $\bar\Delta^e$ is needed, since $C_i(x)$ contains odd powers
of~$x$. Here only its odd part $E$ is needed, because $Q_{2i+1}(x)=c_i(x^2)$ is even in $x$ and the index $s_j=4i+1$
is odd.

\medskip
\noindent
\emph{Example.} The first terms of $E$ are
$$
E(x)=1+x+x^3+x^5+x^6+x^7+x^9+x^{10}+x^{11}+x^{13}+x^{15}+\cdots,
$$
and by Proposition~\ref{prop:x2C}, $c_0(x)=1$, $c_1(x)=1+x$, $c_2(x)=1+x^2+x^4$ and $c_3(x)=1+x+x^2+x^3$. Hence
$$
D_0=[x^0]\,E=1,\quad D_1=[x^2]\bigl(c_1E\bigr)=1,\quad D_2=[x^4]\bigl(c_2E\bigr)=1,\quad D_3=[x^6]\bigl(c_3E\bigr)=1,
$$
and indeed $H_2(\Psi)=H_3(\Psi)=-2$, $H_6(\Psi)=-82$, $H_7(\Psi)=374$, $H_{10}(\Psi)=-418470$, $H_{11}(\Psi)=-648206$,
$H_{14}(\Psi)=-18445778$ and $H_{15}(\Psi)=354212182$ are all congruent to $2$ modulo~$4$.

\subsection{The series \texorpdfstring{$\bar\Delta^e$}{Delta e}}\label{sec:x2E}

Reducing~\eqref{eq:x2gammaquad} modulo~$2$ gives
\begin{equation}\label{eq:x2Kred}
x^4\bar\Gamma^2=(1+x^2)(\bar\Gamma+1).
\end{equation}
Since $\Gamma(x)=\Gamma_0(x^2)$, we have $\bar\Gamma=\bar\Gamma_0^2$, and~\eqref{eq:x2Kred} is
the square of
\begin{equation}\label{eq:x2gamma}
x^2\bar\Gamma_0^2=(1+x)(\bar\Gamma_0+1).
\end{equation}
Since $\Gamma\equiv\Psi\pmod2$ and $\Phi\bigl(\Psi(x),\Psi(x^2)\bigr)=0$, the series $\Phi\bigl(\Gamma(x),\Gamma(x^2)\bigr)\in\Z[[x]]$
is divisible by~$2$. Define $L\in\F_2[[x]]$ as the reduction modulo~$2$ of its half:
$$
L=\overline{\Phi\bigl(\Gamma(x),\Gamma(x^2)\bigr)/2}\,.
$$

\begin{Proposition}\label{prop:x2E}
We have $\bar\Delta^e=1+x\bar\Gamma/(1+x)$. Consequently $E(x)=\bar\Gamma_0(x)/(1+x)$, and $E$ is the unique solution in
$\F_2[[x]]$ of
\begin{equation}\label{eq:x2E}
x^2E(x)^2+E(x)=\frac1{1+x}.
\end{equation}
\end{Proposition}

\begin{proof}
We omit the variable~$x$ when no confusion can arise. First, we compute the series $L$ defined above. Replacing $x$ by $x^2$
in~\eqref{eq:x2gammaquad} shows that $\gamma=\Gamma(x^2)$ is a root of
$$
q(z)=x^8z^2+(1+x^4)\,z-(1+x^4) .
$$
Put $z_0=\Gamma^2$, so that $z_0-\gamma=2\beta(\Gamma)$. By Lemma~\ref{lem:taylor},
$q(\Gamma^2)\equiv2(1+x^4)\beta(\Gamma)\pmod4$. By~\eqref{eq:x2gammaquad}, $x^4\Gamma^2=(1+x^2)(1-\Gamma)$, so
$x^8\Gamma^4=(1+x^2)^2(1-2\Gamma+\Gamma^2)$ and $q(\Gamma^2)=2(1+x^2+x^4)\Gamma^2-2(1+x^2)^2\Gamma+2x^2$. Dividing by~$2$
and reducing modulo~$2$ gives
$$
(1+x^4)\,\bar\beta(\Gamma)=(1+x^2+x^4)\,\bar\Gamma^2+(1+x^4)\,\bar\Gamma+x^2 .
$$
The polynomial $\Phi$ is linear in~$v$, with $\partial_v\Phi\equiv x^4\pmod2$, and $\Gamma(x^2)=\Gamma^2-2\beta(\Gamma)$; so
$$
\Phi\bigl(\Gamma(x),\Gamma(x^2)\bigr)\equiv\Phi(\Gamma,\Gamma^2)+2x^4\beta(\Gamma)\pmod4 .
$$
Substituting
$x^4\Gamma^2=(1+x^2)(1-\Gamma)$ and $x^4\Gamma^3=(1+x^2)(\Gamma-\Gamma^2)$ in~\eqref{eq:x2f} gives
$$
\Phi(\Gamma,\Gamma^2)=-2(1+x^2)(1+2x)\,\Gamma^2+(-2+4x+10x^3)\,\Gamma+2-2x+6x^2-4x^3,
$$
so that
$$
\overline{\Phi(\Gamma,\Gamma^2)/2}=(1+x^2)\,\bar\Gamma^2+(1+x^3)\,\bar\Gamma+1+x+x^2 .
$$
Adding $x^4\bar\beta(\Gamma)$ and writing $\bar\Gamma=\bar\Gamma_0^2$, we get
$$
L=\frac{1+x^2+x^8}{1+x^4}\,\bar\Gamma_0^4+(1+x^3+x^4)\,\bar\Gamma_0^2+1+x+x^2+\frac{x^6}{1+x^4}=S^2+x\,(1+x\bar\Gamma_0)^2,
$$
with
$$
S=\frac{1+x+x^4}{1+x^2}\,\bar\Gamma_0^2+(1+x^2)\,\bar\Gamma_0+1+x+\frac{x^3}{1+x^2}.
$$

Next, insert $\Psi=\Gamma+2\Delta$ into $\Phi\bigl(\Psi(x),\Psi(x^2)\bigr)=0$. Since $\Phi$ has degree~$1$ in each of $u$
and~$v$, this gives exactly
$$
0=\Phi\bigl(\Gamma(x),\Gamma(x^2)\bigr)+2\Delta(x)\,\partial_u\Phi+2\Delta(x^2)\,\partial_v\Phi+8x^4(1+2x)\,\Delta(x)\Delta(x^2),
$$
where the partial derivatives are taken at $\bigl(\Gamma(x),\Gamma(x^2)\bigr)$. Since $\partial_u\Phi\equiv(1+x)^2$ and
$\partial_v\Phi\equiv x^4\pmod 2$, dividing this identity by~$2$ and reducing modulo~$2$ gives
\begin{equation}\label{eq:x2DeltaL}
(1+x)^2\bar\Delta+x^4\bar\Delta^2=L .
\end{equation}
Write $Z=\bar\Delta^e$ and $Y=\bar\Delta^o$, so that $\bar\Delta=Z^2+xY^2$. The left-hand side of~\eqref{eq:x2DeltaL} is
$\bigl((1+x)Z+x^2Z^2+x^3Y^2\bigr)^2+x\bigl((1+x)Y\bigr)^2$, and the uniqueness in~\eqref{eq:evenodd} gives
$(1+x)Y=1+x\bar\Gamma_0$ and
$$
(1+x)Z+x^2Z^2=S+\frac{x^3(1+x^2\bar\Gamma_0^2)}{(1+x)^2}=(1+x)^3\bar\Gamma_0^2+(1+x)^2\bar\Gamma_0+1+x
=(1+x)\bar\Gamma+x+x^2,
$$
where the last step uses~\eqref{eq:x2gamma} multiplied by $1+x$. The series
$Z_1=1+x\bar\Gamma/(1+x)$ satisfies the same equation, since $(1+x)Z_1+x^2Z_1^2=1+x+x\bar\Gamma+x^2+x^4\bar\Gamma^2/(1+x)^2$
and $x^4\bar\Gamma^2/(1+x)^2=\bar\Gamma+1$ by~\eqref{eq:x2Kred}. The two solutions of this equation differ by
$(1+x)/x^2\notin\F_2[[x]]$, so $Z=Z_1$, that is, $\bar\Delta^e=1+x\bar\Gamma/(1+x)$.

Finally,
$\bar\Delta^e=1+(x+x^2)\bar\Gamma_0^2/(1+x)^2=\bigl(1+x\bar\Gamma_0/(1+x)\bigr)^2+x\bigl(\bar\Gamma_0/(1+x)\bigr)^2$, so
$E=(\bar\Delta^e)^o=\bar\Gamma_0/(1+x)$, and by~\eqref{eq:x2gamma},
$x^2E^2+E=\bigl(x^2\bar\Gamma_0^2+(1+x)\bar\Gamma_0\bigr)/(1+x)^2=1/(1+x)$. The two solutions of~\eqref{eq:x2E} differ by $1/x^2$, so
only one lies in $\F_2[[x]]$.
\end{proof}

\subsection{End of the proof}\label{sec:x2end}

By~\eqref{eq:x2Di}, it remains to prove that $D_i=1$ for all $i\ge0$. We use the residue method of
Subsection~\ref{sec:end}.

\begin{Proposition}\label{prop:x2diag}
We have $\sum_{i\ge0}D_i\,y^i=1/(1-y)$ in $\F_2[[y]]$.
\end{Proposition}

\begin{proof}
Over $\F_2$, signs do not matter. Let $\mathcal{A}(y)=\sum_iD_iy^i$. Substituting $t=y/x^2$ in~\eqref{eq:x2cgf} and
using~\eqref{eq:x2Di} gives, in $\F_2((x))[[y]]$,
$$
\mathcal{A}(y)=[x^0]\,\frac{E(x)}{1+(1+x)\,x^{-2}y+y^2}=[x^{-1}]\,\frac{x\,E(x)}{V(x)},\qquad V(x)=(1+y)^2x^2+y\,(1+x).
$$
This is the polynomial of Lemma~\ref{lem:res} with $d=2$, $\eta(y)=(1+y)^2$ and $W(x)=1+x$. Again $V'(x)=y$, so $V$ has two
distinct roots $x_1,x_2$, with $\val(x_i)\ge1/2$. For $w\in\F_2(y)[x,x^{-1}]$ put
$\Theta_w=\sum_iw(x_i)E(x_i)$; note that $x_i\ne0$, since $V(0)=y$. Lemma~\ref{lem:res} gives $\mathcal{A}(y)=\Theta_x/y$.

Put $\lambda=(1+y)^2/y$. Then $x_1+x_2=x_1x_2=1/\lambda$, so $(1+x_1)(1+x_2)=1$. Dividing $V(x_i)=0$ by $y$, by
$yx_i$ and by $yx_i^2$ gives
\begin{equation}\label{eq:x2red}
x_i=\lambda x_i^2+1,\qquad\frac1{x_i}=\lambda x_i+1,\qquad
\frac1{x_i^2}=\lambda+\frac1{x_i}=\lambda+1+\lambda x_i .
\end{equation}

First, by~\eqref{eq:x2E} the series $u=x^2E(x)$ satisfies $u^2+u=x^2/(1+x)$. By Lemma~\ref{lem:sum}(a),
$\Theta_{x^2}^2+\Theta_{x^2}=\sum_ix_i^2/(1+x_i)$. Since $1/(1+x_1)=1+x_2$ and $1/(1+x_2)=1+x_1$,
$$
\frac{x_1^2}{1+x_1}+\frac{x_2^2}{1+x_2}=x_1^2+x_2^2+x_1x_2(x_1+x_2)=\frac1{\lambda^2}+\frac1{\lambda^2}=0 .
$$
Since $\val(\Theta_{x^2})>0$, Lemma~\ref{lem:sum}(b) gives $\Theta_{x^2}=0$. By the first identity
in~\eqref{eq:x2red}, $\Theta_x=\lambda\Theta_{x^2}+\Theta_1=\Theta_1$.

Next, by~\eqref{eq:x2E}, $E(x_i)^2=\bigl(E(x_i)+1/(1+x_i)\bigr)/x_i^2$, so
$$
\Theta_1^2=\sum_iE(x_i)^2=\Theta_{x^{-2}}+\sum_i\frac1{x_i^2(1+x_i)} .
$$
By the last identity in~\eqref{eq:x2red} and $\Theta_x=\Theta_1$, we have
$\Theta_{x^{-2}}=(\lambda+1)\Theta_1+\lambda\Theta_x=\Theta_1$. Moreover, by the same identity and
$1/(1+x_1)=1+x_2$, $1/(1+x_2)=1+x_1$,
$$
\sum_i\frac1{x_i^2(1+x_i)}=(\lambda+1+\lambda x_1)(1+x_2)+(\lambda+1+\lambda x_2)(1+x_1)=\frac1\lambda .
$$
Hence $\Theta_1^2+\Theta_1=y/(1+y)^2$. Write $E(x)=\sum_n\varepsilon_nx^n$. Then
$\Theta_1=\sum_n\varepsilon_n(x_1^n+x_2^n)$, where $x_1^0+x_2^0=2=0$ and $\val(x_1^n+x_2^n)\ge n/2$, so
$\val(\Theta_1)>0$. As in the proof of Proposition~\ref{prop:diag}, $\Theta_1=y/(1+y)$, and
$\mathcal{A}(y)=\Theta_x/y=\Theta_1/y=1/(1-y)$.
\end{proof}

\begin{proof}[Proof of Theorem~\ref{th:second}]
The case $n\equiv2,3\pmod4$ is Theorem~\ref{th:x2A}, and $H_1(G)=1$. By
Proposition~\ref{prop:x2diag}, $D_i=1$ for all $i\ge0$. By~\eqref{eq:x2Di}, $H_m(\Psi)\equiv2\pmod4$ for
$m\equiv2,3\pmod4$, and Proposition~\ref{prop:x2graft}(ii) with $n=m+2\equiv0,1\pmod4$ gives $\vv(H_n(G))=n-2+1=n-1$.
\end{proof}

\section{Conjectures}\label{sec:conj}

The lifting method works only under some conditions. Grafting must remove the powers of~$2$ and give a series
$\Psi\in\Z[[x]]$ satisfying an exact functional equation of Mahler type; the H-fraction of $\bar\Psi$ must be periodic
with all $k_j\le2$, since by Theorem~\ref{thm:mod4}(ii) the other indices of a gap give no information; and, above all,
every coefficient $D_m$ must be equal to~$1$, since $D_m=0$ gives $H_m(\Psi)\equiv0\pmod4$. Some problems very close to
Theorems~\ref{th:intro} and~\ref{th:second} cannot be solved by the method. We give two examples.

\subsection{Shifted Hankel determinants}\label{sec:shifted}

Let $G(x)=S(x)/x=\sum_{n\ge0}s(n+1)x^n$ be the shifted series of the introduction. Its first Hankel determinants are
$$
\begin{array}{c|cccccccccc}
n&1&2&3&4&5&6&7&8&9&10\\\hline
H_n(G)&1&1&-2&0&32&16&-32&128&256&-2816
\end{array}
$$
The determinant $H_4(G)$ vanishes, and we conjecture that it is the only one.

\begin{Conjecture}\label{conj:G}
Let $(s(n))_{n\ge0}$ be Stern's diatomic sequence. For every $n\ge1$ with $n\ne4$, the shifted Hankel determinant
$$
\det\bigl(s(i+j+1)\bigr)_{0\le i,j\le n-1}
$$
is nonzero.
\end{Conjecture}

By~\cite[Proposition~1.4]{Han2016Adv}, $H_n(G)\ne0$ for $n\equiv2,3\pmod4$, since $H_n(G)/2^{n-2}$ is odd for these~$n$.
For $n\equiv0,1\pmod4$ and $n\ge5$, the integer $H_n(G)/2^{n-2}$ is even and, in contrast with Theorem~\ref{th:intro},
its $2$-adic valuation is irregular. So the lifting method, which works modulo~$4$, does not apply.

More generally, for a shift $\ell\ge0$, consider the determinants $\det\bigl(s(i+j+\ell)\bigr)_{0\le i,j\le n-1}$; the
cases $\ell=0$ and $\ell=1$ are Theorem~\ref{th:intro} and Conjecture~\ref{conj:G}. When $\ell$ is a power of~$2$,
exactly one of them seems to vanish.

\begin{Conjecture}\label{conj:shift}
Let $a\ge0$ and $\ell=2^a$. For $n\ge1$, the Hankel determinant $\det\bigl(s(i+j+\ell)\bigr)_{0\le i,j\le n-1}$ is zero
if and only if $n=3\cdot2^a+1$.
\end{Conjecture}

For $a=0$ this is Conjecture~\ref{conj:G}. We checked Conjecture~\ref{conj:shift} for $a\le4$ and $n\le1000$.

\subsection{The series \texorpdfstring{$xG_1$}{xG1}}\label{sec:xG}

For the Stern-like sequence, the roles are exchanged: Theorem~\ref{th:second} is about $G_1$ itself, while the series
$xG_1$ behaves like the shifted Stern series~$G$. The first Hankel determinants of $xG_1$ are
$$
\begin{array}{c|cccccccccc}
n&1&2&3&4&5&6&7&8&9&10\\\hline
H_n(xG_1)&0&-1&2&-4&-32&-240&-672&-1984&43008&628480
\end{array}
$$
The determinant $H_1(xG_1)$ vanishes, and we conjecture that it is the only one.

\begin{Conjecture}\label{conj:xG}
Let $G_1(x)=\prod_{k\ge0}\bigl(1-x^{2^{k+1}}-2x^{3\cdot2^k}\bigr)$ be the generating function of the Stern-like sequence.
For every $n\ge2$, the Hankel determinant $H_n(xG_1)$ is nonzero.
\end{Conjecture}

We checked Conjecture~\ref{conj:xG} for $n\le600$. For $2\le n\le200$ with $n\equiv0,2,3\pmod4$, the integer
$H_n(xG_1)/2^{n-2}$ is odd. For $n\equiv1\pmod4$ and $n\ge5$, it is divisible by~$4$, and its $2$-adic valuation is
irregular. So the lifting method does not apply.

\section*{Use of AI}
The question of the nonvanishing of the Hankel determinants of Stern's sequence was raised by the author.
The AI assistant Claude (Anthropic) was used, under the author's direction, to explore proof strategies and to edit
the text.

\bibliographystyle{amsplain}
\providecommand{\bysame}{\leavevmode\hbox to3em{\hrulefill}\thinspace}
\providecommand{\MR}{\relax\ifhmode\unskip\space\fi MR }
\providecommand{\MRhref}[2]{%
  \href{http://www.ams.org/mathscinet-getitem?mr=#1}{#2}
}
\providecommand{\href}[2]{#2}

\end{document}